\documentclass[11pt]{amsart}
\usepackage[utf8]{inputenc}
\usepackage{amsmath,amssymb,amsthm,mathtools}
\usepackage{geometry}
\usepackage{hyperref}

\newtheorem{theorem}{Theorem}[section]
\newtheorem{lemma}[theorem]{Lemma}
\newtheorem{proposition}[theorem]{Proposition}
\newtheorem{corollary}[theorem]{Corollary}
\theoremstyle{definition}
\newtheorem{definition}[theorem]{Definition}

\theoremstyle{remark}
\newtheorem{remark}[theorem]{Remark}
\numberwithin{equation}{section}

\newcommand{\N}{\mathbb{N}}
\newcommand{\Z}{\mathbb{Z}}
\newcommand{\eps}{\varepsilon}
\newcommand{\Gl}[3]{G\ell^{#1}_{#2,#3}}

\newcommand{\lpq}[2]{\ell_{#1,#2}}
\newcommand{\nrm}[2]{\|#1\|_{#2}}
\newcommand{\hookto}{\hookrightarrow}

\begin{document}

\title{On grand Lorentz sequence spaces}

\author{Makhpal Manarbek}
\address[M. Manarbek]{Nazarbayev University, Astana, Kazakhstan}
\email{makhpal.manarbek@nu.edu.kz}

\author{Serzhan Bassarov}
\address[S. Bassarov]{Nazarbayev University, Astana, Kazakhstan}
\email{bassarov.serzhan98@gmail.com}

\author{Bismah Jamil}
\address[B. Jamil]{Heriot-Watt International Faculty, K. Zhubanov Aktobe Regional University, Aktobe, Kazakhstan}
\email{jamilbismah1@gmail.com}

\author{Nazerke Tleukhanova}
\address[N. Tleukhanova]{L.N. Gumilyov Eurasian National University, Astana, Kazakhstan}
\email{tleukhanova@rambler.ru}

\begin{abstract}
In this paper, we introduce and examine the discrete grand Lorentz space. We establish several structural properties and well-known functional inequalities for these spaces. Defining these spaces on a set with infinite counting measure highlights their novelty and potential for further research.
\end{abstract}

\maketitle

\section{Introduction}
Grand function spaces originated with the introduction of grand Lebesgue spaces $L^{p),\theta}(\Omega)$, $|\Omega|<\infty$, in \cite{IS} to study the integrability of Jacobians under minimal assumptions. This framework was subsequently developed further in \cite{F,FK,FFGKR}. The grand Lebesgue norm is defined by
\[
\|f\|_{L^{p),\theta}(\Omega)}
=\sup_{0<\eps<p-1}\eps^{\theta/(p-\eps)}
\|f\|_{L^{p-\eps}(\Omega)}.
\]
This norm is constructed from Lebesgue norms with exponents smaller than $p$. On sets of finite measure, these norms are weaker than $\|\cdot\|_{L^p}$, so that $L^p(\Omega)\hookto L^{p),\theta}(\Omega)$. An appropriate modification of this construction was proposed in \cite{SU} to account for the absence of monotonicity of the classical Lebesgue scale on sets of infinite measure. The discrete counterpart, known as grand Lebesgue sequence spaces, was introduced in \cite{RSU}. More recently, grand Lorentz spaces $GL^\theta_{p,q}(\Omega)$, with $|\Omega|<\infty$, were introduced in \cite{NRS}, where aggrandisation is applied to the principal index $p$ of the Lorentz space $L_{p,q}(\Omega)$. Within this framework, boundedness results for convolution operators, Young's and O'Neil's inequalities, a Hardy--Littlewood--Sobolev type inequality, and a K\"othe duality theorem were established. Related grand Lorentz spaces, in which aggrandisation is derived from the Lorentz norm, were investigated in \cite{AFH}. Anisotropic grand Lorentz spaces were introduced in \cite{MTM}, while Bochkarev-type inequalities for Fourier coefficients of functions belonging to these spaces were obtained in \cite{TM}.

The natural range of the map $f\mapsto\{\hat f(k)\}_{k\in\Z}$ lies in sequence spaces on $\mathbb{Z}$. For example, $f\in L^p(\mathbb T)$, $1<p<2$, implies $\{\hat f(k)\}\in\lpq{p'}{p}$ by the Hardy--Littlewood--Paley theorem \cite[Ch.~XII]{Z}. Estimates relating function spaces on $\mathbb T$ to Lorentz sequence spaces are provided by Hardy--Littlewood and Bochkarev-type inequalities \cite{HL,Boch,TM}. The corresponding estimates for Fourier coefficients give rise to a broader hierarchy of Lorentz sequence spaces when grand Lorentz function spaces are considered.

In harmonic analysis, many operators admit discrete analogues acting on sequences, including the discrete fractional integral (discrete Riesz potential) and the discrete Hilbert transform \cite[Theorem~381]{HLP}, \cite{SW}. The behaviour of these operators is frequently characterised by logarithmic factors near the endpoint exponents. Grand and small spaces provide a convenient framework for capturing such logarithmic gains and losses. The definition of grand spaces requires suitable modification in the discrete setting, since the Lorentz scale exhibits monotonicity in $p$ in the reverse direction under the infinite counting measure on $\mathbb Z$. Furthermore, small spaces, viewed as sets, are independent of the parameter $\theta$ (Proposition~\ref{prop:small}), while the embeddings between spaces with different principal indices remain unaffected by both grand and small modifications (Proposition~\ref{prop:P4}).

Although grand Lebesgue sequence spaces were introduced in \cite{RSU}, to the best of our knowledge, the grand scale has not yet been developed for Lorentz sequence spaces $\lpq{p}{q}$. Our main objective is to construct the discrete analogue of the framework developed in \cite{NRS}. Specifically, we replace the finite measure space $\Omega$ by $\Z$ equipped with the counting measure, the integral over $(0,1)$ with weight $dt/t$ by a sum over $\N$ with weight $1/n$, and the rearrangement $f^*$ of a function by the rearrangement $a^*$ of a sequence. Particular attention is required in the discrete setting, where Lorentz sequence spaces increase with $p$:
\[
\lpq{p}{q}\hookto\lpq{p_1}{q},
\qquad 0<p<p_1\le\infty.
\]
In contrast, on sets of finite measure, the embeddings proceed in the opposite direction. Accordingly, the perturbation $1/p\mapsto 1/p-\eps$ of the reciprocal principal index yields a larger space than $\lpq{p}{q}$, whereas the perturbation $1/p\mapsto 1/p+\eps$ produces the corresponding smaller spaces. Within this framework, we construct the following scale (see Definition~\ref{def:main} and Theorem~\ref{thm:prop}):
\[
\Gl{-\theta}{p}{q}\hookto \lpq{p}{q}
\hookto\Gl{\theta}{p}{q},\qquad \theta>0.
\]
\medskip

The paper is organised as follows. In Section~\ref{sec:prelim}, we collect the facts on Lorentz sequence spaces that are used later, paying particular attention to the uniformity of constants with respect to the exponents. In particular, we provide self-contained proofs of O'Neil's rearrangement inequality on $\Z$ and O'Neil's convolution inequality with constants uniform on compact sets of exponents (Lemmas~\ref{lem:rearr} and~\ref{lem:oneil}). In Section~\ref{sec:def}, we introduce grand Lorentz sequence spaces, establish the quasi-norm property, describe the structure of the small spaces (Proposition~\ref{prop:small}), compare the new spaces with Lorentz--Karamata sequence spaces, and obtain an equivalent description of the grand quasi-norm in terms of blocks (Theorem~\ref{thm:LK}). We also establish their basic properties and embeddings (Theorem~\ref{thm:prop} and Proposition~\ref{prop:P4}), together with a generalised H\"older inequality (Theorem~\ref{thm:holder}). In Section~\ref{sec:oneil}, we establish an O'Neil-type inequality for discrete convolution in grand Lorentz sequence spaces (Theorem~\ref{thm:oneil}) and apply it to a discrete power-logarithmic Riesz-type operator (Corollary~\ref{cor:riesz}).

Throughout the paper, $A\lesssim B$ means $A\le CB$ with a constant $C>0$ independent of the sequences involved and of the auxiliary parameter $\eps$, while $A\asymp B$ means $A\lesssim B\lesssim A$. For $1\le p\le\infty$, we write $p'$ for the conjugate exponent, $1/p+1/p'=1$. We adopt the convention $0^0=1$.
\section{Lorentz sequence space}\label{sec:prelim}

Let $a=\{a_k\}_{k\in\Z}$ be a real- or complex-valued sequence. Its distribution function is
\[
d_a(y)=\#\{k\in\Z:\ |a_k|>y\},\qquad y\ge0,
\]
and its non-increasing rearrangement is the sequence $a^*=\{a^*_n\}_{n\in\N}$,
\[
a^*_n=\inf\{y\ge0:\ d_a(y)\le n-1\},\qquad n\in\N ,
\]
with $\inf\emptyset=+\infty$. In other words, $a^*_n=a^*(n-1)$, where $a^*(t)=\inf\{y\ge0:\ d_a(y)\le t\}$, $t\ge0$, is the classical decreasing rearrangement of $a$ with respect to the counting measure on $\Z$; see \cite[Ch.~2, Definition~1.5]{BS}, \cite{CC}. Since $d_a$ is non-increasing and right-continuous, the infimum is attained whenever it is finite, so that
\[
a^*_n=\min\{y\ge0:\ d_a(y)\le n-1\}\quad\text{and}\quad d_a(a^*_n)\le n-1 .
\]
If $|a_k|\to 0$ as $|k|\to\infty$, then $a^*_n$ is the $n$-th largest of the numbers $|a_k|$, counted with multiplicity. If $|c_k|\le|d_k|$ for all $k$, then $c^*_n\le d^*_n$ for all $n$.

For $0<p<\infty$ and $0<q\le\infty$ the Lorentz sequence space $\lpq{p}{q}$ consists of all sequences $a$ for which
\[
\nrm{a}{\lpq{p}{q}}=
\begin{cases}
\displaystyle\Big(\sum_{n=1}^\infty\big(n^{1/p}a^*_n\big)^q\frac1n\Big)^{1/q}, & 0<q<\infty,\\[3mm]
\displaystyle\sup_{n\in\N}n^{1/p}a^*_n, & q=\infty,
\end{cases}
\]
is finite; see \cite[Ch.~4]{BS}, \cite[Ch.~5]{BL}, \cite{CC}. We have $\lpq{p}{p}=\ell^p$ with equality of norms, and $\ell_{1,1}=\ell^1$. The norm depends only on $a^*$ and is monotone with respect to pointwise domination. We shall repeatedly use the following elementary facts.

\begin{lemma}\label{lem:lorentz}
Let $0<r<\infty$ and $0<q\le\infty$.
\begin{enumerate}
\item[(i)] If $0<r<r_1<\infty$, then $\nrm{a}{\lpq{r_1}{q}}\le \nrm{a}{\lpq{r}{q}}$.
\item[(ii)] $\nrm{a}{\lpq{r}{\infty}}\le 2^{1/r}\nrm{a}{\lpq{r}{q}}$.
\item[(iii)] If $0<q<q_1\le\infty$, then $\nrm{a}{\lpq{r}{q_1}}\le 2^{\frac1r(1-\frac q{q_1})}\nrm{a}{\lpq{r}{q}}$.
\end{enumerate}
In particular, the constants in (ii) and (iii) are bounded by $2^{1/r_0}$ whenever $1/r\le 1/r_0$.
\end{lemma}

\begin{proof}
(i) follows from $n^{1/r_1}\le n^{1/r}$, $n\in\N$.

(ii) We may assume $q<\infty$. Put $s=q/r>0$. We claim that $\sum_{k=1}^n k^{s-1}\ge 2^{-s}n^s$ for all $n\in\N$. If $s\le1$, then $k^{s-1}\ge n^{s-1}$ for $k\le n$ and the sum is at least $n^s$. If $s>1$ and $n\ge2$, the sum contains at least $n/2$ terms with $k\ge n/2$, each of them at least $(n/2)^{s-1}$; for $n=1$ the claim is trivial. Since $a^*$ is non-increasing,
\[
\nrm{a}{\lpq{r}{q}}^q\ge (a^*_n)^q\sum_{k=1}^n k^{q/r-1}\ge 2^{-q/r}\big(n^{1/r}a^*_n\big)^q ,
\]
which gives (ii).

(iii) For $q_1<\infty$,
\[
\nrm{a}{\lpq{r}{q_1}}^{q_1}=\sum_{n=1}^\infty\big(n^{1/r}a^*_n\big)^{q_1-q}\big(n^{1/r}a^*_n\big)^{q}\frac1n
\le \nrm{a}{\lpq{r}{\infty}}^{q_1-q}\nrm{a}{\lpq{r}{q}}^{q},
\]
and it remains to apply (ii). The case $q_1=\infty$ is (ii).
\end{proof}

The next lemma is H\"older's inequality for Lorentz sequence spaces with an explicit constant.

\begin{lemma}[H\"older's inequality in $\lpq{p}{q}$, \cite{ON}, \cite{CC}]\label{lem:holderlorentz}
Let $0<p,p_1,p_2<\infty$, $0<q,q_1,q_2\le\infty$, and
\[
\frac1p=\frac1{p_1}+\frac1{p_2},\qquad \frac1q\le\frac1{q_1}+\frac1{q_2}.
\]
Then
\[
\nrm{ab}{\lpq{p}{q}}\le C\,\nrm{a}{\lpq{p_1}{q_1}}\nrm{b}{\lpq{p_2}{q_2}},
\]
and in the case $\frac1q=\frac1{q_1}+\frac1{q_2}$ one can take $C=2^{\frac1p+\frac1q}$.
\end{lemma}

\begin{proof}
Let first $\frac1q=\frac1{q_1}+\frac1{q_2}$. For $m\in\N$ we have, using $d_a(a^*_m)\le m-1$ and $d_b(b^*_m)\le m-1$, $\#\{k:\ |a_kb_k|>a^*_mb^*_m\}\le\#\{k:|a_k|>a^*_m\}+\#\{k:|b_k|>b^*_m\}\le 2m-2$, hence $(ab)^*_{2m}\le(ab)^*_{2m-1}\le a^*_mb^*_m$. Let $q<\infty$. For $n\in\{2m-1,2m\}$ we have $n^{q/p-1}\le 2^{q/p}m^{q/p-1}$, therefore
\[
\nrm{ab}{\lpq{p}{q}}^q\le 2\cdot2^{q/p}\sum_{m=1}^\infty \big(m^{1/p_1}a^*_m\big)^q\big(m^{1/p_2}b^*_m\big)^q\frac1m ,
\]
and H\"older's inequality for series with exponents $q_1/q$ and $q_2/q$ completes the proof. The case $q=\infty$ is analogous. If $\frac1q<\frac1{q_1}+\frac1{q_2}$, define $\tilde q$ by $\frac1{\tilde q}=\frac1{q_1}+\frac1{q_2}$; then $\tilde q<q$ and, by Lemma~\ref{lem:lorentz}(iii), $\nrm{ab}{\lpq{p}{q}}\le 2^{1/p}\nrm{ab}{\lpq{p}{\tilde q}}$.
\end{proof}

The following lemma gives the quasi-triangle inequality in $\lpq{r}{q}$ with a constant that is uniform in the principal index.

\begin{lemma}\label{lem:qtri}
Let $0<r<\infty$, $0<q\le\infty$ and $1/r\le1/r_0$. Then
\[
\nrm{a+b}{\lpq{r}{q}}\le C\big(\nrm{a}{\lpq{r}{q}}+\nrm{b}{\lpq{r}{q}}\big),\qquad C=2^{\frac1{r_0}+\frac1q}\max\{1,2^{\frac1q-1}\}.
\]
\end{lemma}

\begin{proof}
For $m\in\N$ we have $d_{a+b}(a^*_m+b^*_m)\le d_a(a^*_m)+d_b(b^*_m)\le 2m-2$, so $(a+b)^*_{n}\le(a+b)^*_{2m-1}\le a^*_m+b^*_m$ for $n\in\{2m-1,2m\}$. For such $n$, $n^{q/r-1}\le (2m)^{q/r}/m$. Hence, for $q<\infty$,
\[
\nrm{a+b}{\lpq{r}{q}}^q\le 2\cdot 2^{q/r}\sum_{m=1}^\infty m^{q/r-1}(a^*_m+b^*_m)^q .
\]
If $q\ge1$ we apply Minkowski's inequality; if $q<1$ we use $(x+y)^q\le x^q+y^q$ and then $(x^q+y^q)^{1/q}\le2^{1/q-1}(x+y)$. The case $q=\infty$ is similar.
\end{proof}

For sequences $a,b$ on $\Z$ the discrete convolution is
\[
(a*b)_n=\sum_{k\in\Z}a_kb_{n-k},\qquad n\in\Z ,
\]
whenever the series converges absolutely. For non-negative sequences $(a*b)_n\in[0,\infty]$ is always defined, and the inequalities below, applied to $|a|$ and $|b|$, show that $a*b$ is well defined whenever the right-hand sides are finite.

We now prove O'Neil's rearrangement inequality for the discrete convolution on $\Z$.

\begin{lemma}[O'Neil's rearrangement inequality on $\Z$, cf. \cite{ON}]\label{lem:rearr}
Let $a,b$ be non-negative sequences on $\Z$ and $h=a*b$. Then for all $t>0$
\[
h^*(t)\le 3\,t\,a^{**}(t)\,b^{**}(t)+\int_t^\infty a^*(u)b^*(u)\,du .
\]
\end{lemma}

\begin{proof}
\emph{Step 1: finitely supported sequences.} For $N\in\N$ put $A_N=\sum_{n\le N}a^*_n$, $B_N=\sum_{n\le N}b^*_n$, and $S_N(h)=\sup_{|E|=N}\sum_{k\in E}h_k=\sum_{n\le N}h^*_n$. We claim
\begin{equation}\label{eq:SN}
S_N(h)\le A_NB_N+N\sum_{m>N}a^*_mb^*_m .
\end{equation}
Let $\alpha=a^*_N$, $\beta=b^*_N$, and decompose $a=a_1+a_2$, $b=b_1+b_2$ with $a_1=(a-\alpha)_+$, $a_2=\min(a,\alpha)$ and similarly for $b$. Then $\|a_1\|_1=\sum_{m:\,a^*_m>\alpha}(a^*_m-\alpha)\le A_N-N\alpha=:x$, $\|a_2\|_\infty\le\alpha$, and $(a_2)^*_m=\min(a^*_m,\alpha)$, which equals $\alpha$ for $m\le N$ and $a^*_m$ for $m>N$; the same holds for $b$ with $y:=B_N-N\beta$. Put $u=N\alpha$, $v=N\beta$. For $|E|=N$:
\begin{itemize}
\item $\sum_E a_1*b_1\le\|a_1\|_1\|b_1\|_1\le xy$;
\item $\sum_E a_1*b_2\le N\|a_1*b_2\|_\infty\le N\|a_1\|_1\|b_2\|_\infty\le xv$, and likewise $\sum_Ea_2*b_1\le uy$;
\item $\sum_Ea_2*b_2\le N\|a_2*b_2\|_\infty$, and by the Hardy--Littlewood rearrangement inequality \cite[Ch.~X]{HLP} $(a_2*b_2)_n=\sum_ka_2(k)b_2(n-k)\le\sum_m(a_2)^*_m(b_2)^*_m=N\alpha\beta+\sum_{m>N}a^*_mb^*_m$; thus $\sum_Ea_2*b_2\le uv+N\sum_{m>N}a^*_mb^*_m$.
\end{itemize}
Adding the four estimates, $S_N(h)\le(x+u)(y+v)+N\sum_{m>N}a^*_mb^*_m\le A_NB_N+N\sum_{m>N}a^*_mb^*_m$, since $x+u\le A_N$, $y+v\le B_N$. This is \eqref{eq:SN}.

Now let $t\ge1$ and $N=\lfloor t\rfloor$, so $t/2<N\le t$. Since $h^*(t)=h^*_{N+1}\le h^*_N\le S_N(h)/N$, \eqref{eq:SN} gives
\[
h^*(t)\le\frac{A_NB_N}N+\sum_{m>N}a^*_mb^*_m .
\]
Here $A_N\le\int_0^ta^*=ta^{**}(t)$ and $1/N<2/t$, so the first term is at most $2ta^{**}(t)b^{**}(t)$. Further $\sum_{m>N}a^*_mb^*_m=\int_N^\infty a^*b^*=\int_N^t+\int_t^\infty$, and since $a^*b^*$ is constant on $[N,N+1)$, $\int_N^ta^*b^*\le a^*(t)b^*(t)\le a^{**}(t)b^{**}(t)\le ta^{**}(t)b^{**}(t)$. This proves the claim for $t\ge1$.

For $0<t<1$ we have $h^*(t)=h^*_1=\sup h\le\sum_ma^*_mb^*_m$ by the Hardy--Littlewood inequality, and $\sum_ma^*_mb^*_m=\int_t^\infty a^*b^*+ta^*_1b^*_1=\int_t^\infty a^*b^*+ta^{**}(t)b^{**}(t)$.

\emph{Step 2: general sequences.} Put $a_j=a\mathbf 1_{\{|k|\le j\}}$, $b_j=b\mathbf 1_{\{|k|\le j\}}$. Then $a_j*b_j\uparrow a*b$ pointwise, hence $(a_j*b_j)^*_n\uparrow(a*b)^*_n$ for each $n$, while $a_j^*\le a^*$, $b_j^*\le b^*$, $a_j^{**}\le a^{**}$, $b_j^{**}\le b^{**}$. Passing to the limit in Step~1 gives the claim.
\end{proof}

As a consequence, we obtain O'Neil's convolution inequality in Lorentz sequence spaces with constants that are uniform with respect to the exponents.

\begin{lemma}[O'Neil's inequality with uniform constants, cf. \cite{ON}]\label{lem:oneil}
Let $1\le s,s_1,s_2\le\infty$ with $\frac1s\le\frac1{s_1}+\frac1{s_2}$, and let $\mathcal K\subset(0,1)^3$ be a compact set of triples $(1/P,1/Q,1/R)$ with $1+\frac1Q=\frac1P+\frac1R$. Then there is a constant $C_0=C_0(\mathcal K,s,s_1,s_2)$ such that
\[
\nrm{a*b}{\lpq{Q}{s}}\le C_0\,\nrm{a}{\lpq{P}{s_1}}\nrm{b}{\lpq{R}{s_2}}
\]
for all $(1/P,1/Q,1/R)\in\mathcal K$ and all sequences $a,b$.
\end{lemma}

\begin{proof}
Replacing $a,b$ by $|a|,|b|$ we may assume $a,b\ge0$, since $|a*b|\le|a|*|b|$. 

\emph{Reduction.} Choose $s_1'\ge s_1$, $s_2'\ge s_2$ with $\frac1{s_1'}+\frac1{s_2'}=\frac1s$ (possible since $\frac1s\le\frac1{s_1}+\frac1{s_2}$). By Lemma~\ref{lem:lorentz}(iii), $\nrm{a}{\lpq{P}{s_1'}}\le2^{1/P}\nrm{a}{\lpq{P}{s_1}}$ and similarly for $b$; the factors $2^{1/P}$, $2^{1/R}$ are bounded by $4$ on $\mathcal K$. So we may assume $\frac1s=\frac1{s_1}+\frac1{s_2}$; then $s_1,s_2\ge s\ge1$.

\emph{Norm equivalence.} For $0<r<\infty$ and $0<m\le\infty$ let $[a]_{r,m}=\big\|t^{1/r}a^*(t)\big\|_{L^m((0,\infty),dt/t)}$. Then $[a]_{r,\infty}=\nrm{a}{\lpq{r}{\infty}}$, and for $m<\infty$, with $x=m/r$,
\[
[a]_{r,m}^m=\sum_{n}(a^*_n)^m\int_{n-1}^nt^{x-1}dt,\qquad \int_{n-1}^nt^{x-1}dt=\omega_n\,n^{x-1},
\]
where $\omega_1=1/x$ and, for $n\ge2$, $\omega_n$ lies between $1$ and $2^{1-x}$ because $t/n\in[\frac12,1]$. Hence $\kappa^{-1}\nrm{a}{\lpq{r}{m}}\le[a]_{r,m}\le\kappa\nrm{a}{\lpq{r}{m}}$ with $\kappa$ depending continuously on $1/r$ (for fixed $m$), hence bounded when $1/r$ ranges over a compact subset of $(0,\infty)$.

\emph{Hardy's inequalities} \cite[Ch.~IX]{HLP}. For $\varphi\ge0$, $1\le m\le\infty$, and $\|\cdot\|_m$ the norm of $L^m((0,\infty),dt/t)$:
\[
\text{(H1)}\ \ \|t^\beta\varphi^{**}\|_m\le\tfrac1{1-\beta}\|t^\beta\varphi\|_m\ (0<\beta<1),\qquad
\text{(H2)}\ \ \Big\|t^\gamma\!\int_t^\infty\!\varphi(u)\frac{du}u\Big\|_m\le\tfrac1\gamma\|t^\gamma\varphi\|_m\ (\gamma>0).
\]
Both follow from Minkowski's inequality and the dilation invariance of $dt/t$: $t^\beta\varphi^{**}(t)=\int_0^1x^{-\beta}(tx)^\beta\varphi(tx)\,dx$ and $t^\gamma\int_t^\infty\varphi(u)\frac{du}u=\int_1^\infty x^{-\gamma}(tx)^\gamma\varphi(tx)\frac{dx}x$.

\emph{Conclusion.} Let $h=a*b$. Since $\frac1Q+1=\frac1P+\frac1R$, Lemma~\ref{lem:rearr} gives
\[
[h]_{Q,s}\le3\big\|(t^{1/P}a^{**})(t^{1/R}b^{**})\big\|_s+\Big\|t^{1/Q}\int_t^\infty\big(u\,a^*b^*\big)\frac{du}u\Big\|_s .
\]
By (H2) with $\gamma=1/Q$ the last term is at most $Q\|(t^{1/P}a^*)(t^{1/R}b^*)\|_s$. By H\"older's inequality in $L^s(dt/t)$ with $\frac1s=\frac1{s_1}+\frac1{s_2}$ and by (H1) with $\beta=1/P$, $1/R$ (note $0<1/P,1/R<1$),
\[
[h]_{Q,s}\le\big(3P'R'+Q\big)\,[a]_{P,s_1}[b]_{R,s_2}.
\]
Combining with the norm equivalence, and noting that $P',R',Q$, $\kappa$ are bounded on $\mathcal K$, proves the lemma.
\end{proof}

\section{Grand Lorentz sequence spaces}\label{sec:def}
This section introduces grand Lorentz sequence spaces. Similar to the classical setting, the transition from the continuous to the discrete framework results in the reversal or failure of several inequalities, partly due to the infinite underlying measure.

For $0<p<\infty$ and a real number $\eps$ with $\frac1p-\eps>0$ we define $p_\eps$ by
\[
\frac1{p_\eps}=\frac1p-\eps .
\]
Thus $p_\eps>p$ for $\eps>0$ and $p_{-\eps}<p$ for $\eps>0$. By Lemma~\ref{lem:lorentz}(i), for fixed $q$ the function $\eps\mapsto\nrm{a}{\lpq{p_\eps}{q}}$ is non-increasing on $(-\infty,1/p)$. This property is particularly important to define grand Lorentz sequence spaces.

We now introduce the main object of the paper.

\begin{definition}\label{def:main}
Let $0<p<\infty$, $0<q\le\infty$ and $\theta\in\mathbb R$. The \emph{grand Lorentz sequence space} $\Gl{\theta}{p}{q}$ is the set of all sequences $a=\{a_k\}_{k\in\Z}$ for which
\begin{equation}\label{eq:def}
\nrm{a}{\Gl{\theta}{p}{q}}=
\begin{cases}
\displaystyle\sup_{0<\eps<1/p}\eps^{\theta}\,\nrm{a}{\lpq{p_\eps}{q}}, & \theta>0,\\[3mm]
\nrm{a}{\lpq{p}{q}}, & \theta=0,\\[1mm]
\displaystyle\inf_{0<\eps<1}\eps^{\theta}\,\nrm{a}{\lpq{p_{-\eps}}{q}}, & \theta<0,
\end{cases}
\end{equation}
is finite with $q<\infty$. For $q=\infty$,
\[
\nrm{a}{\Gl{\theta}{p}{\infty}}=\sup_{0<\eps<1/p}\ \sup_{n\in\N}\eps^{\theta}n^{\frac1p-\eps}a^*_n ,\qquad
\nrm{a}{\Gl{-\theta}{p}{\infty}}=\inf_{0<\eps<1}\ \sup_{n\in\N}\eps^{-\theta}n^{\frac1p+\eps}a^*_n .
\]
\end{definition}
\begin{remark}
    It should be noted that the following nested embeddings
    \[\Gl{-\theta}{p}{q}\hookto\lpq{p}{q}\hookto\Gl{\theta}{p}{q}\]
    hold for $\theta>0$. The proof of this fact is given in Theorem~\ref{thm:prop}, where we prove the embeddings.
\end{remark}
The next lemma shows that the range of the parameter $\eps$ in \eqref{eq:def} can be reduced to any interval $(0,\delta)$ at the cost of a constant.

\begin{lemma}\label{lem:delta}
Let $0<p<\infty$, $0<q\le\infty$ and $\theta>0$.
\begin{enumerate}
\item[(i)] If $0<\delta\le1/p$, then
\[
\sup_{0<\eps<\delta}\eps^{\theta}\nrm{a}{\lpq{p_\eps}{q}}\le\nrm{a}{\Gl{\theta}{p}{q}}\le (p\delta)^{-\theta}\sup_{0<\eps<\delta}\eps^{\theta}\nrm{a}{\lpq{p_\eps}{q}} .
\]
\item[(ii)] If $0<\delta\le1$, then
\[
\nrm{a}{\Gl{-\theta}{p}{q}}\le\inf_{0<\eps<\delta}\eps^{-\theta}\nrm{a}{\lpq{p_{-\eps}}{q}}\le\delta^{-\theta}\nrm{a}{\Gl{-\theta}{p}{q}} .
\]
\end{enumerate}
\end{lemma}

\begin{proof}
(i) The left inequality is obvious. Let $\delta\le\eps<1/p$ and $0<\eps'<\delta$. By the monotonicity of $\eps\mapsto\nrm{a}{\lpq{p_\eps}{q}}$,
\[
\eps^\theta\nrm{a}{\lpq{p_\eps}{q}}\le p^{-\theta}\nrm{a}{\lpq{p_{\eps'}}{q}}=(p\eps')^{-\theta}\,\eps'^{\theta}\nrm{a}{\lpq{p_{\eps'}}{q}} .
\]
Letting $\eps'\uparrow\delta$ we obtain the right inequality.

(ii) The left inequality is obvious. Let $\delta\le\eps<1$ and $0<\eps'<\delta$. Then $\nrm{a}{\lpq{p_{-\eps'}}{q}}\le\nrm{a}{\lpq{p_{-\eps}}{q}}$ and $\eps^{\theta}\le1$, whence
\[
\eps'^{-\theta}\nrm{a}{\lpq{p_{-\eps'}}{q}}\le\eps'^{-\theta}\,\eps^{-\theta}\nrm{a}{\lpq{p_{-\eps}}{q}} .
\]
Letting $\eps'\uparrow\delta$, the infimum over $(0,\delta)$ is at most $\delta^{-\theta}\eps^{-\theta}\nrm{a}{\lpq{p_{-\eps}}{q}}$ for every $\eps\in[\delta,1)$. Since also the infimum over $(0,\delta)$ is at most $\delta^{-\theta}$ times itself, we get the right inequality.
\end{proof}





\subsection{Structural Properties and Inequalities}

The next proposition establishes the quasi-norm property of the grand spaces and describes the small spaces as sets.

\begin{proposition}\label{prop:small}
Let $0<p<\infty$, $0<q\le\infty$ and $\theta>0$.
\begin{enumerate}
\item[(i)] $\nrm{\cdot}{\Gl{\theta}{p}{q}}$ is a quasi-norm, with quasi-triangle constant $C=2^{\frac1p+\frac1q}\max\{1,2^{\frac1q-1}\}$ independent of $\theta$.
\item[(ii)] As a set,
\[
\Gl{-\theta}{p}{q}=\bigcup_{\eps>0}\lpq{p_{-\eps}}{q},
\]
and in particular it does \emph{not depend on} $\theta>0$. The functional $\nrm{\cdot}{\Gl{-\theta}{p}{q}}$ is positively homogeneous, satisfies $\nrm{a}{\Gl{-\theta}{p}{q}}\ge\nrm{a}{\lpq{p}{q}}$ (so it vanishes only at $a=0$), and is non-decreasing in $\theta$; $\Gl{-\theta}{p}{q}$ is a linear space. We make no claim that this functional is subadditive; it is used below only through the inequalities in which it appears.
\item[(iii)] For every $\theta'>0$ we have $\Gl{-\theta}{p}{q}\subsetneq\ell_{p,q,-\theta'}$ in the notation introduced before Theorem~\ref{thm:LK}; more precisely, $\ell_{p_{-\eps},q}\subset\ell_{p,q,-\theta'}$ for all $\eps>0$, $\theta'>0$, while the sequence $a^*_n=n^{-1/p}(\ln(n+1))^{\beta}$ with $\beta<-\theta'-1/q$ ($\beta<-\theta'$ if $q=\infty$) lies in $\ell_{p,q,-\theta'}$ but in no $\ell_{p_{-\eps},q}$.
\end{enumerate}
\end{proposition}

\begin{proof}
(i) follows from Lemma~\ref{lem:qtri} with $r=p_\eps$, $1/r\le1/p$: $\eps^\theta\nrm{a+b}{\lpq{p_\eps}{q}}\le C(\eps^\theta\nrm{a}{\lpq{p_\eps}{q}}+\eps^\theta\nrm{b}{\lpq{p_\eps}{q}})$, and we take the supremum.

(ii) If $a\in\lpq{p_{-\eps}}{q}$ for some $\eps\in(0,1)$ then the infimum in \eqref{eq:def} is at most $\eps^{-\theta}\nrm{a}{\lpq{p_{-\eps}}{q}}<\infty$; conversely a finite infimum forces $\nrm{a}{\lpq{p_{-\eps}}{q}}<\infty$ for some $\eps$. Since $\nrm{a}{\lpq{p_{-\eps}}{q}}$ is non-decreasing in $\eps$, the spaces $\lpq{p_{-\eps}}{q}$ increase as $\eps\downarrow0$, so the union is a linear space and unions over $\eps\in(0,1)$ and over $\eps>0$ coincide. The remaining properties follow from $\eps^{-\theta}\ge1$ and $\nrm{a}{\lpq{p_{-\eps}}{q}}\ge\nrm{a}{\lpq{p}{q}}$, and from $\eps^{-\theta}\le\eps^{-\theta'}$ for $\theta\le\theta'$, $\eps<1$.

(iii) Let $a\in\ell_{p_{-\eps},q}$. By Lemma~\ref{lem:lorentz}(ii), $\sup_nn^{\frac1p+\eps}a^*_n<\infty$, hence $n^{1/p}(\ln(n+1))^{\theta'}a^*_n\lesssim n^{-\eps}(\ln(n+1))^{\theta'}$ and $\sum_nn^{-\eps q}(\ln(n+1))^{\theta'q}\frac1n<\infty$. For the example, $\sum_n\big(n^{1/p}(\ln(n+1))^{\theta'}a^*_n\big)^q\frac1n=\sum_n(\ln(n+1))^{(\beta+\theta')q}\frac1n<\infty$ iff $(\beta+\theta')q<-1$, while $n^{\frac1p+\eps}a^*_n\to\infty$ for every $\eps>0$. (If the sequence $n^{-1/p}(\ln(n+1))^\beta$ is not monotone for small $n$, change finitely many terms; this does not affect any of the memberships.)
\end{proof}

For $0<p<\infty$, $0<q\le\infty$ and $\theta\in\mathbb R$, the Lorentz--Karamata sequence space $\ell_{p,q,\theta}$ consists of all sequences $a$ with
\[
\nrm{a}{\ell_{p,q,\theta}}=\Big(\sum_{n=1}^\infty\big(n^{1/p}(\ln(n+1))^{-\theta}a^*_n\big)^q\frac1n\Big)^{1/q}<\infty
\]
(the usual modification if $q=\infty$). For $\theta>0$ we have $\lpq{p}{q}\hookto\ell_{p,q,\theta}$ and $\ell_{p,q,-\theta}\hookto\lpq{p}{q}$.

The next theorem compares the grand Lorentz sequence spaces with the Lorentz--Karamata sequence spaces and gives an equivalent block description of the grand quasi-norm.

\begin{theorem}\label{thm:LK}
Let $0<p<\infty$, $0<q\le\infty$ and $\theta>0$. Then
\begin{enumerate}
\item[(i)] $\Gl{\theta}{p}{\infty}=\ell_{p,\infty,\theta}$, more precisely
\[
\nrm{a}{\Gl{\theta}{p}{\infty}}\asymp\sup_{n\in\N}\frac{n^{1/p}}{(\ln(n+1))^{\theta}}\,a^*_n ;
\]
\item[(ii)] $\ell_{p,q,\theta}\hookto\Gl{\theta}{p}{q}\hookto\ell_{p,\infty,\theta}$;
\item[(iii)] $\Gl{-\theta}{p}{q}\hookto\ell_{p,q,-\theta}$, that is,
\[
\Big(\sum_{n=1}^\infty\big(n^{1/p}(\ln(n+1))^{\theta}a^*_n\big)^q\frac1n\Big)^{1/q}\lesssim\nrm{a}{\Gl{-\theta}{p}{q}} ;
\]
\item[(iv)] if $q<\infty$, then, with $c_n=(n^{1/p}a^*_n)^q/n$,
\[
\nrm{a}{\Gl{\theta}{p}{q}}\asymp\sup_{j\in\N}\ j^{-\theta}\Big(\sum_{n\le e^j}c_n\Big)^{1/q},
\]
with constants depending only on $p,q,\theta$.
\end{enumerate}
\end{theorem}

\begin{proof}
(i) Interchanging the two suprema and applying Lemma~\ref{lem:opt} with $A=1/p$,
\[
\nrm{a}{\Gl{\theta}{p}{\infty}}=\sup_{n\in\N}n^{1/p}a^*_n\sup_{0<\eps<1/p}\eps^\theta n^{-\eps}\asymp\sup_{n\in\N}n^{1/p}(\ln(n+1))^{-\theta}a^*_n .
\]

(ii) Let $q<\infty$. For every $\eps\in(0,1/p)$, by Lemma~\ref{lem:opt},
\[
\eps^{\theta}\nrm{a}{\lpq{p_\eps}{q}}=\Big(\sum_{n=1}^\infty\big(\eps^\theta n^{-\eps}\big)^q\big(n^{1/p}a^*_n\big)^q\frac1n\Big)^{1/q}\le c_2\nrm{a}{\ell_{p,q,\theta}},
\]
which gives the first embedding. For the second, Lemma~\ref{lem:lorentz}(ii) gives $\nrm{a}{\lpq{p_\eps}{\infty}}\le2^{1/p}\nrm{a}{\lpq{p_\eps}{q}}$, so $\nrm{a}{\Gl{\theta}{p}{\infty}}\le2^{1/p}\nrm{a}{\Gl{\theta}{p}{q}}$, and we apply (i). (For $q=\infty$ the first embedding is (i).)

(iii) For every $\eps\in(0,1)$, by Lemma~\ref{lem:opt} with $A=1$,
\[
\eps^{-\theta}\nrm{a}{\lpq{p_{-\eps}}{q}}=\Big(\sum_{n=1}^\infty\big(\eps^{-\theta}n^{\eps}\big)^q\big(n^{1/p}a^*_n\big)^q\frac1n\Big)^{1/q}\ge c_2^{-1}\nrm{a}{\ell_{p,q,-\theta}} ,
\]
and it remains to take the infimum over $\eps$. The case $q=\infty$ is the same.

(iv) Let $S(x)=\sum_{n\le x}c_n$ and $M=\sup_{j\ge1}j^{-\theta}S(e^j)^{1/q}$.

\emph{Lower bound.} If $j>p$, take $\eps=1/j<1/p$; since $n^{-q/j}\ge e^{-q}$ for $n\le e^j$,
$\nrm{a}{\Gl{\theta}{p}{q}}\ge j^{-\theta}\big(\sum_{n\le e^j}n^{-q/j}c_n\big)^{1/q}\ge e^{-1}j^{-\theta}S(e^j)^{1/q}$. If $1\le j\le p$, take $\eps_0=\frac1{2p}$: $\nrm{a}{\Gl{\theta}{p}{q}}\ge\eps_0^\theta e^{-\eps_0j}S(e^j)^{1/q}\ge\eps_0^\theta e^{-1/2}\,j^{-\theta}S(e^j)^{1/q}$. Hence $M\lesssim\nrm{a}{\Gl{\theta}{p}{q}}$.

\emph{Upper bound.} Fix $\eps\in(0,1/p)$ and let $T_k=\sum_{n<e^{k+1}}c_n\le S(e^{k+1})\le M^q(k+1)^{\theta q}$, $T_{-1}=0$. Since $n^{-\eps q}\le e^{-\eps qk}$ on $[e^k,e^{k+1})$, Abel summation gives
\[
\sum_nn^{-\eps q}c_n\le\sum_{k\ge0}e^{-\eps qk}(T_k-T_{k-1})=(1-e^{-\eps q})\sum_{k\ge0}T_ke^{-\eps qk}\le\eps q\,M^q\sum_{k\ge0}(k+1)^{\theta q}e^{-\eps qk}.
\]
For $0<z=\eps q\le q/p$ one has $\sum_{k\ge0}(k+1)^{\theta q}e^{-zk}\le C(p,q,\theta)z^{-\theta q-1}$ (compare with $\Gamma(\theta q+1)z^{-\theta q-1}$ as $z\to0$). Therefore $\eps^{\theta q}\sum_nn^{-\eps q}c_n\le C'M^q$, and taking the supremum over $\eps$ gives $\nrm{a}{\Gl{\theta}{p}{q}}\lesssim M$.
\end{proof}

The following theorem collects the basic embeddings in the scale $\Gl{\theta}{p}{q}$ for a fixed principal index $p$.

\begin{theorem}\label{thm:prop}
Let $0<p<\infty$ and $0<q\le\infty$.
\begin{enumerate}
\item[(P1)] If $\theta>0$, then
\begin{equation*}\label{eq:sandwich}
\nrm{a}{\Gl{\theta}{p}{q}}\le p^{-\theta}\nrm{a}{\lpq{p}{q}},\qquad \nrm{a}{\lpq{p}{q}}\le\nrm{a}{\Gl{-\theta}{p}{q}},
\end{equation*}
that is, $\Gl{-\theta}{p}{q}\hookto\lpq{p}{q}\hookto\Gl{\theta}{p}{q}$. In particular, $\Gl{-\theta}{p}{p}\hookto\ell^p\hookto\Gl{\theta}{p}{p}$.
\item[(P2)] If $\theta\le\theta_1$, then $\Gl{\theta}{p}{q}\hookto\Gl{\theta_1}{p}{q}$.
\item[(P3)] If $0<q<q_1\le\infty$, then $\Gl{\theta}{p}{q}\hookto\Gl{\theta}{p}{q_1}$ for every $\theta\in\mathbb R$.
\end{enumerate}
\end{theorem}

\begin{proof}
(P1) For $0<\eps<1/p$ we have $\eps^\theta\le p^{-\theta}$ and, by Lemma~\ref{lem:lorentz}(i), $\nrm{a}{\lpq{p_\eps}{q}}\le\nrm{a}{\lpq{p}{q}}$. For $0<\eps<1$ we have $\eps^{-\theta}\ge1$ and $\nrm{a}{\lpq{p_{-\eps}}{q}}\ge\nrm{a}{\lpq{p}{q}}$.

(P2) If $0<\theta\le\theta_1$, then $\eps^{\theta_1}\le p^{\theta-\theta_1}\eps^{\theta}$ for $0<\eps<1/p$. If $\theta\le\theta_1<0$, then $\eps^{\theta_1}\le\eps^{\theta}$ for $0<\eps<1$. The remaining cases follow from these two and (P1).

(P3) By Lemma~\ref{lem:lorentz}(iii), $\nrm{a}{\lpq{p_{\pm\eps}}{q_1}}\le C\nrm{a}{\lpq{p_{\pm\eps}}{q}}$ with $C=2^{1/p+1}$ independent of $\eps$; take the supremum or the infimum over $\eps$.
\end{proof}

The next proposition concerns embeddings between spaces with different principal indices.

\begin{proposition}\label{prop:P4}
If $0<p<p_1<\infty$, then $\Gl{\theta}{p}{q}\hookto\Gl{\theta_1}{p_1}{q_1}$ for all $\theta,\theta_1\in\mathbb R$ and all $0<q,q_1\le\infty$.
\end{proposition}

\begin{proof}
By (P2), (P3), $\Gl{\theta}{p}{q}\hookto\Gl{|\theta|}{p}{\infty}$, and by Theorem~\ref{thm:LK}(i) (if $\theta=0$, by the definition of $\lpq{p}{\infty}$ and Lemma~\ref{lem:lorentz}(ii)),
\[
a^*_n\lesssim n^{-1/p}(\ln(n+1))^{|\theta|}\nrm{a}{\Gl{\theta}{p}{q}},\qquad n\in\N .
\]
Let $\eps_0=\min\{\tfrac12,\tfrac12(\tfrac1p-\tfrac1{p_1})\}$. Then $\tfrac1{p_1}+\eps_0-\tfrac1p\le-\eps_0$, hence
\[
\nrm{a}{\lpq{(p_1)_{-\eps_0}}{q_1}}\lesssim\Big(\sum_{n=1}^\infty n^{-\eps_0q_1}(\ln(n+1))^{|\theta|q_1}\frac1n\Big)^{1/q_1}\nrm{a}{\Gl{\theta}{p}{q}}\lesssim\nrm{a}{\Gl{\theta}{p}{q}}
\]
(with the obvious modification for $q_1=\infty$). Since $\nrm{a}{\Gl{-\lambda}{p_1}{q_1}}\le\eps_0^{-\lambda}\nrm{a}{\lpq{(p_1)_{-\eps_0}}{q_1}}$ for every $\lambda>0$, we obtain $\Gl{\theta}{p}{q}\hookto\Gl{-\lambda}{p_1}{q_1}$, and the claim follows from (P1)--(P2).
\end{proof}

Finally, we prove a H\"older-type inequality that pairs grand and small spaces.

\begin{theorem}\label{thm:holder}
Let $0<p,p_1,p_2<\infty$, $0<q,q_1,q_2\le\infty$, $\frac1p=\frac1{p_1}+\frac1{p_2}$, $\frac1q=\frac1{q_1}+\frac1{q_2}$, and $\theta>0$. Then
\begin{equation}\label{eq:holder}
\nrm{ab}{\lpq{p}{q}}\lesssim\nrm{a}{\Gl{\theta}{p_1}{q_1}}\nrm{b}{\Gl{-\theta}{p_2}{q_2}} .
\end{equation}
In particular, if $1<p<\infty$ and $1\le q\le\infty$, then
\begin{equation}\label{eq:holder1}
\sum_{k\in\Z}|a_kb_k|\lesssim\nrm{a}{\Gl{\theta}{p}{q}}\nrm{b}{\Gl{-\theta}{p'}{q'}} .
\end{equation}
\end{theorem}

\begin{proof}
Let $\delta=\min\{1,1/(2p_1)\}$. By Lemma~\ref{lem:delta}(ii), there is $\rho\in(0,\delta)$ such that $\rho^{-\theta}\nrm{b}{\lpq{(p_2)_{-\rho}}{q_2}}\le2\delta^{-\theta}\nrm{b}{\Gl{-\theta}{p_2}{q_2}}$ (if $b=0$ there is nothing to prove). Since $\frac1p=\big(\frac1{p_1}-\rho\big)+\big(\frac1{p_2}+\rho\big)$ and $\rho<1/p_1$, Lemma~\ref{lem:holderlorentz} gives
\[
\nrm{ab}{\lpq{p}{q}}\le2^{\frac1p+\frac1q}\,\rho^\theta\nrm{a}{\lpq{(p_1)_\rho}{q_1}}\cdot\rho^{-\theta}\nrm{b}{\lpq{(p_2)_{-\rho}}{q_2}}\le 2^{1+\frac1p+\frac1q}\delta^{-\theta}\nrm{a}{\Gl{\theta}{p_1}{q_1}}\nrm{b}{\Gl{-\theta}{p_2}{q_2}} .
\]
For \eqref{eq:holder1} take $p_1=p$, $p_2=p'$, $q_1=q$, $q_2=q'$, and use $\ell_{1,1}=\ell^1$.
\end{proof}
\section{O'Neil's inequality in grand Lorentz sequence spaces}\label{sec:oneil}

Throughout this section $1<p<q<\infty$ and $r$ is defined by
\[
\frac1r=1+\frac1q-\frac1p ,
\]
so that $1<r<q$, $\frac1{r'}=\frac1p-\frac1q$, $\frac1{p'}=\frac1r-\frac1q$ and $\frac1p+\frac1r=1+\frac1q$. We fix
\[
\delta_0=\frac14\min\Big\{\frac1q,\frac1{p'},\frac1{r'}\Big\}.
\]
Let $\mathcal K_0$ be the set of triples $(1/P,1/Q,1/R)$ with $|1/P-1/p|,|1/Q-1/q|,|1/R-1/r|\le2\delta_0$ and $\frac1P+\frac1R=1+\frac1Q$. Using $\frac1p=\frac1q+\frac1{r'}$, $\frac1r=\frac1q+\frac1{p'}$ and $\frac1{q'}=\frac1{p'}+\frac1{r'}$ one checks that $\mathcal K_0$ is a compact subset of $(0,1)^3$: for instance $\frac1p-2\delta_0>\frac1q-2\delta_0>0$ and $\frac1p+2\delta_0<1$ because $2\delta_0<\frac1{p'}$, and similarly for the other coordinates. Hence, by Lemma~\ref{lem:oneil}, for fixed $s,s_1,s_2$ there is a constant $C_0$ with
\begin{equation}\label{eq:C0}
\nrm{a*b}{\lpq{Q}{s}}\le C_0\nrm{a}{\lpq{P}{s_1}}\nrm{b}{\lpq{R}{s_2}}\qquad\text{for all }(1/P,1/Q,1/R)\in\mathcal K_0.
\end{equation}
All exponent triples below will be checked to lie in $\mathcal K_0$. The quantities $\delta_0$ and $\mathcal K_0$ are symmetric under the interchange $(p,s_1)\leftrightarrow(r,s_2)$.

For a signed index $\sigma\in\mathbb R$ we write $\Gl{\sigma}{p}{s}$ as in Definition~\ref{def:main}; in particular $\Gl{0}{p}{s}=\lpq{p}{s}$.

The main result of this section is an O'Neil-type inequality for the discrete convolution in the grand Lorentz scale; it shows that the grand indices add under convolution.

\begin{theorem}[O'Neil-type inequality]\label{thm:oneil}
Let $1<p<q<\infty$, $\frac1r=1+\frac1q-\frac1p$, $1\le s,s_1,s_2\le\infty$, $\frac1s\le\frac1{s_1}+\frac1{s_2}$, and $\theta_0,\theta\ge0$. Then
\begin{align}
\nrm{a*b}{\Gl{\theta_0+\theta}{q}{s}}&\lesssim\nrm{a}{\Gl{\theta_0}{p}{s_1}}\nrm{b}{\Gl{\theta}{r}{s_2}},\label{eq:on1}\\
\nrm{a*b}{\Gl{-(\theta_0+\theta)}{q}{s}}&\lesssim\nrm{a}{\Gl{-\theta_0}{p}{s_1}}\nrm{b}{\Gl{-\theta}{r}{s_2}},\label{eq:on2}\\
\nrm{a*b}{\Gl{\theta-\theta_0}{q}{s}}&\lesssim\nrm{a}{\Gl{-\theta_0}{p}{s_1}}\nrm{b}{\Gl{\theta}{r}{s_2}},\label{eq:on3}\\
\nrm{a*b}{\Gl{\theta_0-\theta}{q}{s}}&\lesssim\nrm{a}{\Gl{\theta_0}{p}{s_1}}\nrm{b}{\Gl{-\theta}{r}{s_2}}.\label{eq:on4}
\end{align}
In \eqref{eq:on3} and \eqref{eq:on4} the index $\theta-\theta_0$, respectively $\theta_0-\theta$, may have either sign (with $\Gl{0}{q}{s}=\lpq{q}{s}$).
\end{theorem}

\begin{proof}
We abbreviate $\|\cdot\|_{Q,s}=\nrm{\cdot}{\lpq{Q}{s}}$. If a factor is zero there is nothing to prove.

\emph{Proof of \eqref{eq:on1}.} Put $\Theta=\theta_0+\theta>0$ (the case $\Theta=0$ is Lemma~\ref{lem:oneil}). Let $0<\eps<\delta_0$ and
\[
\eta=\frac{\theta_0}{\Theta}\eps,\qquad\rho=\frac{\theta}{\Theta}\eps,\qquad \eta+\rho=\eps .
\]
Then $\frac1{p_\eta}+\frac1{r_\rho}=\frac1p+\frac1r-\eps=1+\frac1{q_\eps}$, the triple lies in $\mathcal K_0$, and \eqref{eq:C0} gives
\[
\eps^{\Theta}\|a*b\|_{q_\eps,s}\le C_0\,\eps^{\Theta}\eta^{-\theta_0}\rho^{-\theta}\cdot\eta^{\theta_0}\|a\|_{p_\eta,s_1}\cdot\rho^{\theta}\|b\|_{r_\rho,s_2}
\le C_0\,c(\theta_0,\theta)\nrm{a}{\Gl{\theta_0}{p}{s_1}}\nrm{b}{\Gl{\theta}{r}{s_2}},
\]
where $c(\theta_0,\theta)=\Theta^{\Theta}\theta_0^{-\theta_0}\theta^{-\theta}$ (if $\theta_0=0$ then $\eta=0$ and the factor $\eta^{\pm\theta_0}$ is absent, $\|a\|_{p_0,s_1}=\|a\|_{p,s_1}$; similarly for $\theta=0$). Taking the supremum over $\eps\in(0,\delta_0)$ and using Lemma~\ref{lem:delta}(i) (with $\delta=\delta_0\le1/q$) we obtain \eqref{eq:on1}.

\emph{Proof of \eqref{eq:on2}.} By Lemma~\ref{lem:delta}(ii) there are $\eta,\rho\in(0,\delta_0)$ such that
\[
\eta^{-\theta_0}\|a\|_{p_{-\eta},s_1}\le2\delta_0^{-\theta_0}\nrm{a}{\Gl{-\theta_0}{p}{s_1}},\qquad
\rho^{-\theta}\|b\|_{r_{-\rho},s_2}\le2\delta_0^{-\theta}\nrm{b}{\Gl{-\theta}{r}{s_2}}
\]
(if $\theta_0=0$ we take $\eta=0$, and similarly for $\theta$). Put $\eps=\eta+\rho<2\delta_0<1$. Since $\frac1{p_{-\eta}}+\frac1{r_{-\rho}}=1+\frac1{q_{-\eps}}$, the triple lies in $\mathcal K_0$, and $\eps^{-(\theta_0+\theta)}\le\eta^{-\theta_0}\rho^{-\theta}$,
\[
\nrm{a*b}{\Gl{-(\theta_0+\theta)}{q}{s}}\le\eps^{-(\theta_0+\theta)}\|a*b\|_{q_{-\eps},s}\le C_0\,\eta^{-\theta_0}\|a\|_{p_{-\eta},s_1}\,\rho^{-\theta}\|b\|_{r_{-\rho},s_2},
\]
which gives \eqref{eq:on2}.

\emph{Proof of \eqref{eq:on3}.} If $\theta_0=0$, then $a\in\lpq{p}{s_1}$ and we put $\eta=0$ below; otherwise, by Lemma~\ref{lem:delta}(ii), choose $\eta\in(0,\delta_0)$ with $\eta^{-\theta_0}\|a\|_{p_{-\eta},s_1}\le2\delta_0^{-\theta_0}\nrm{a}{\Gl{-\theta_0}{p}{s_1}}$. Recall that $\|b\|_{r_\rho,s_2}\le\rho^{-\theta}\nrm{b}{\Gl{\theta}{r}{s_2}}$ for $0<\rho<1/r$ (for $\theta=0$ this is Lemma~\ref{lem:lorentz}(i)).

\emph{Case $\theta\ge\theta_0$.} Let $0<\eps<\delta_0$ and $\rho=\eps+\eta<2\delta_0<1/r$. Then $\frac1{p_{-\eta}}+\frac1{r_{\rho}}=1+\frac1{q_\eps}$, the triple lies in $\mathcal K_0$, and with $\theta_1=\theta-\theta_0\ge0$,
\[
\eps^{\theta_1}\|a*b\|_{q_\eps,s}\le C_0\,\frac{\eps^{\theta_1}\eta^{\theta_0}}{\rho^{\theta_1+\theta_0}}\cdot\eta^{-\theta_0}\|a\|_{p_{-\eta},s_1}\cdot\rho^{\theta}\|b\|_{r_\rho,s_2} .
\]
The fraction does not exceed $1$ since $\eps,\eta\le\rho$. Taking the supremum over $\eps\in(0,\delta_0)$ and applying Lemma~\ref{lem:delta}(i) we obtain \eqref{eq:on3}. (If $\theta_1=0$, we let $\eps\downarrow0$; since $\|\cdot\|_{q_\eps,s}\uparrow\|\cdot\|_{q,s}$ by monotone convergence, the left side tends to $\|a*b\|_{q,s}$.)

\emph{Case $\theta<\theta_0$.} Then $\theta_0>0$ and $\eta\in(0,\delta_0)$ is as above. Put $\eps=\rho=\eta/2$. Then $\frac1{p_{-\eta}}+\frac1{r_{\eta/2}}=1+\frac1{q_{-\eta/2}}$, the triple lies in $\mathcal K_0$, and since $\eta/2<1$,
\[
\nrm{a*b}{\Gl{-(\theta_0-\theta)}{q}{s}}\le(\eta/2)^{-(\theta_0-\theta)}\|a*b\|_{q_{-\eta/2},s}\le C_0(\eta/2)^{-\theta_0}\|a\|_{p_{-\eta},s_1}\cdot(\eta/2)^{\theta}\|b\|_{r_{\eta/2},s_2}\le C_02^{\theta_0}\,\eta^{-\theta_0}\|a\|_{p_{-\eta},s_1}\nrm{b}{\Gl{\theta}{r}{s_2}},
\]
which gives \eqref{eq:on3}.

\emph{Proof of \eqref{eq:on4}.} Since $a*b=b*a$, \eqref{eq:on4} is \eqref{eq:on3} applied to the pair $(b,a)$ with the roles $(p,s_1,\theta_0)\leftrightarrow(r,s_2,\theta)$; the hypotheses are symmetric under this interchange.
\end{proof}

The next proposition shows that, for equal parameters, the mixed inequalities hold with the Lorentz space $\lpq{q}{s}$ as the target space.

\begin{proposition}[Mixed inequalities at the level of sets]\label{prop:set}
Under the assumptions of Theorem~\ref{thm:oneil}, if $\theta>0$ then
\[
\nrm{a*b}{\lpq{q}{s}}\lesssim\nrm{a}{\Gl{-\theta}{p}{s_1}}\nrm{b}{\Gl{\theta}{r}{s_2}},\qquad
\nrm{a*b}{\lpq{q}{s}}\lesssim\nrm{a}{\Gl{\theta}{p}{s_1}}\nrm{b}{\Gl{-\theta}{r}{s_2}} .
\]
\end{proposition}

\begin{proof}
By Lemma~\ref{lem:delta}(ii) choose $\eta\in(0,\delta_0)$ with $\eta^{-\theta}\|a\|_{p_{-\eta},s_1}\le2\delta_0^{-\theta}\nrm{a}{\Gl{-\theta}{p}{s_1}}$. For $0<\eps<\delta_0$ put $\rho=\eps+\eta\in[\eta,2\delta_0)$. As in the proof of \eqref{eq:on3}, $\|a*b\|_{q_\eps,s}\le C_0\|a\|_{p_{-\eta},s_1}\|b\|_{r_\rho,s_2}$ and $\|b\|_{r_\rho,s_2}\le\rho^{-\theta}\nrm{b}{\Gl{\theta}{r}{s_2}}\le\eta^{-\theta}\nrm{b}{\Gl{\theta}{r}{s_2}}$. The bound is uniform in $\eps$; letting $\eps\downarrow0$ and using monotone convergence gives the first inequality. The second follows by commutativity.
\end{proof}

\subsection{A discrete power-logarithmic Riesz-type operator}

Let $0<\alpha<1$, $\theta\ge0$ and $\kappa=e^{\theta/(1-\alpha)}$. Consider the kernel
\[
K_{\alpha,\theta}(n)=(1+|n|)^{\alpha-1}\big(\ln(\kappa+|n|)\big)^{\theta},\qquad n\in\Z,
\]
and the associated operator
\[
I_{\alpha,\theta}a(n)=(a*K_{\alpha,\theta})(n)=\sum_{k\in\Z}a_k\,(1+|n-k|)^{\alpha-1}\big(\ln(\kappa+|n-k|)\big)^{\theta}.
\]
The choice of $\kappa$ guarantees that $x\mapsto(1+x)^{\alpha-1}(\ln(\kappa+x))^\theta$ is non-increasing on $[0,\infty)$: its logarithmic derivative equals $\frac{\alpha-1}{1+x}+\frac{\theta}{(\kappa+x)\ln(\kappa+x)}\le\frac{\alpha-1}{1+x}+\frac{1-\alpha}{\kappa+x}\le0$, because $\ln(\kappa+x)\ge\ln\kappa=\theta/(1-\alpha)$ and $\kappa\ge1$. For $\theta=0$, $I_{\alpha,0}$ is the classical discrete Riesz potential (discrete fractional integral). Its boundedness from $\ell^p$ to $\ell^q$, $1<p<q<\infty$, $\alpha=\frac1p-\frac1q$, is the discrete Hardy--Littlewood--Sobolev inequality of Hardy, Littlewood and P\'olya \cite[Theorem~381]{HLP}; see also Stein and Wainger \cite{SW}. Corollary~\ref{cor:riesz} below extends this result to the power-logarithmic kernels and to the grand Lorentz scale; for $\theta=\theta_0=0$, $\tau=p$ it gives $I_{\alpha,0}:\ell^p\to\lpq{q}{p}\hookto\ell^q$.

As an application, we obtain the boundedness of a discrete power-logarithmic Riesz-type operator in the grand Lorentz scale.

\begin{corollary}\label{cor:riesz}
Let $1<p<q<\infty$, $\alpha=\frac1p-\frac1q$, $\theta\ge0$ and $1\le\tau\le\infty$.
\begin{enumerate}
\item[(i)] For every $\theta_0\ge0$ the operator $I_{\alpha,\theta}$ is bounded from $\Gl{\theta_0}{p}{\tau}$ to $\Gl{\theta_0+\theta}{q}{\tau}$. In particular, $I_{\alpha,\theta}:\lpq{p}{\tau}\to\Gl{\theta}{q}{\tau}$ and $I_{\alpha,\theta}:\ell^p\to\Gl{\theta}{q}{p}$ are bounded.
\item[(ii)] For every $\theta_0\ge0$ the operator $I_{\alpha,\theta}$ is bounded from $\Gl{-\theta_0}{p}{\tau}$ to $\Gl{\theta-\theta_0}{q}{\tau}$ (the target index $\theta-\theta_0$ may be negative or zero). In particular, $I_{\alpha,\theta}:\Gl{-\theta}{p}{\tau}\to\lpq{q}{\tau}$ is bounded, and by Proposition~\ref{prop:set} this holds, for every $\theta>0$, on the whole set $\bigcup_{\eps>0}\lpq{p_{-\eps}}{\tau}$.
\end{enumerate}
\end{corollary}

\begin{proof}
Let $\frac1r=1+\frac1q-\frac1p$, so that $\alpha=1-\frac1r$. Since $K=K_{\alpha,\theta}$ is even and non-increasing in $|n|$, its rearrangement is $K^*_m=K(\lfloor m/2\rfloor)$, $m\in\N$, and therefore $K^*_m\asymp m^{\alpha-1}(\ln(m+1))^\theta$. By Theorem~\ref{thm:LK}(i),
\[
\nrm{K}{\Gl{\theta}{r}{\infty}}\asymp\sup_{m\in\N}m^{1/r}(\ln(m+1))^{-\theta}K^*_m\asymp\sup_{m\in\N}m^{\frac1r+\alpha-1}=1 .
\]
Now (i) follows from \eqref{eq:on1} and (ii) from \eqref{eq:on3}, applied with $b=K$, $s=s_1=\tau$, $s_2=\infty$. (For $\theta=0$ the kernel is in $\lpq{r}{\infty}$ directly.)
\end{proof}

\section*{Authors’ contributions}
There was an equal amount of contribution from all authors. All authors read and approved the final manuscript.
\section*{Generative AI tools declaration}
The authors employed Claude Opus 5.5 (Anthropic) for language refinement and restructuring of the manuscript. All content and argumentation were conceived, verified, and finalized by the authors.

\end{document}